\documentclass[11pt,a4paper]{article}
\usepackage[width=157mm,height=241mm,headheight=15pt,headsep=7mm,footskip=12mm]{geometry}
\usepackage{amsmath,amssymb,amsthm,mathtools}
\usepackage{microtype,fancyhdr,xcolor}
\usepackage{tikz}
\DeclareMathSizes{10}{10}{8}{6}
\definecolor{link}{rgb}{0.04,0.20,0.35}
\usepackage[unicode,
  pdfauthor={Ruixuan Li},
  pdftitle={A short proof of exponential decay in two-dimensional O(N) models}]{hyperref}
\newtheorem{theorem}{Theorem}[section]
\newtheorem{lemma}[theorem]{Lemma}
\newtheorem{prop}[theorem]{Proposition}
\theoremstyle{definition}
\newtheorem*{definition}{Definition}
\theoremstyle{remark}

\numberwithin{equation}{section}
\newcommand{\R}{\mathbb R}
\newcommand{\Z}{\mathbb Z}

\newcommand{\E}{\mathbb E}
\newcommand{\Prob}{\mathbb P}
\newcommand{\1}{\mathbf 1}
\newcommand{\iu}{\mathrm i}
\newcommand{\dd}{\,\mathrm d}
\newcommand{\bE}{\mathbf E}
\newcommand{\bP}{\mathbf P}
\newcommand{\ex}{\mathbf e_1}
\newcommand{\ey}{\mathbf e_2}
\newcommand{\ez}{\mathbf e_3}
\newcommand{\cF}{\mathcal F}
\newcommand{\Is}{\mathrm{Is}}
\newcommand{\XY}{\mathrm{XY}}
\newcommand{\ang}[1]{\langle #1\rangle}
\newcommand{\op}{\mathrm{op}}
\DeclareMathOperator{\dist}{dist}
\begin{document}
\thispagestyle{plain}\enlargethispage{\baselineskip}
\begin{center}
  \vspace*{-14mm}
  {\LARGE\bfseries A short proof of exponential decay\\[4pt]
    in two-dimensional $O(N)$ models\par}
  \vspace{6pt}
  \renewcommand{\thefootnote}{\fnsymbol{footnote}}
  {\large Ruixuan Li\footnote[1]{School of Mathematical Sciences, Peking University%
    \enspace\textperiodcentered\enspace
    \href{mailto:2300010605@stu.pku.edu.cn}{2300010605@stu.pku.edu.cn}}\par}
\end{center}
\begin{abstract}
We give a short proof that for $N\ge3$ the two-point function of the
classical $O(N)$ model on the square lattice decays exponentially at
every positive temperature. We compare two independent integer currents
to control the stiffness across scales. This yields an annulus crossing
estimate for Wolff clusters, from which exponential decay follows by a
Peierls argument.
\end{abstract}

\section{Introduction}\label{intro}
Polyakov's 1975 renormalization group analysis of the two-dimensional
$O(N)$ sigma model ($N\ge3$) revealed asymptotic freedom and suggested
exponential decay of spin correlations for a nondegenerate vacuum
\cite[p.~80]{Polyakov}. Using spin waves on $S^2$, OpenAI
\cite[Theorem~1.1]{OAI} proved exponential decay on finite subgraphs of
$\Z^2$ with free boundary conditions. Independently, Ding, Huang and Yang
\cite[Theorem~1.1]{DHY} gave a loop soup proof in boxes.
See also \cite{NLSM} for a different proof based on spin stiffness.

In this paper, we give a soft probabilistic proof based on percolation, integer currents and the geometry of \(S^2\).
We define the $O(N)$ model on a finite graph $G=(V,E)$ by the probability measure
\begin{equation}\label{model}
 \frac{1}{Z_{G,b}^{(N)}}\exp\Big(\sum_{xy\in E} b_{xy}\sigma_x\cdot\sigma_y\Big)
 \prod_{x\in V}\omega_N(\dd\sigma_x),
\end{equation}
where $\omega_N$ is the uniform probability measure on $S^{N-1}$ and
$b=(b_e)_{e\in E}$ is a family of nonnegative coupling constants.
Let $\ang{\cdot}^{(N)}_{G,b}$ denote expectation under this measure.

\begin{theorem}\label{main}
For every $0<\beta<\infty$ there exist $c_\beta>0$ and $C_\beta<\infty$
such that for every finite subgraph $G$ of $\Z^2$ with free boundary
conditions, every integer $N\ge3$ and every choice of coupling constants
$0\le b_e\le\beta$, we have
\begin{equation}\label{decay}
 0\le\ang{\sigma_x\cdot\sigma_y}^{(N)}_{G,b}
 \le C_\beta e^{-c_\beta\|x-y\|_\infty}
 \qquad (x,y\in V).
\end{equation}
\end{theorem}

The paper is organized as follows. In Section~\ref{clusters}, we use a
Peierls argument to reduce Theorem~\ref{main} to an annulus crossing
estimate for the Wolff cluster model.
In Section~\ref{sec:annulus-proof}, we prove the annulus crossing estimate
(Proposition~\ref{annulus}). In Section~\ref{proj}, we prove the two comparison inequalities.

\subsection*{Discussion on the use of AI}

The author's original motivation was to prove the existence of a massive
scaling limit for the two-dimensional Heisenberg model using percolation
theory instead of renormalization group methods. OpenAI's GPT-6.3 Astra
produced a preliminary draft of a proposed proof. While reviewing this
draft, the author realized that some of the ideas therein could be used
to give a short proof of exponential decay. The present paper is a
by-product of this investigation.

The proof presented here was subsequently developed through extensive
interactions between the author and the model. The model contributed
substantially to the discovery of the mathematical arguments. The first
draft of the present paper was 14 pages long. The author reorganized
the proof from a percolation perspective and introduced several
simplifications, reducing the manuscript to 8 pages. 

The model was also used extensively in drafting and revising the
manuscript, reviewing the literature and preparing the figure. The
author has reviewed the entire manuscript and takes full responsibility
for its mathematical content and correctness.

\section{The Wolff cluster representation}\label{clusters}

We focus on the Heisenberg model ($N=3$) first. Let
$\sigma_x=(s_xr_x,\tau_x)$ with $r_x=|\sigma_x^{(1)}|$,
$s_x\in\{\pm1\}$ and $\tau_x\in\R^2$. For a pair of adjacent vertices $x,y$,
we have
\[
 b_e\,\sigma_x\cdot\sigma_y
 =d_e s_xs_y+b_e\,\tau_x\cdot\tau_y,\quad d_e=b_e r_xr_y.
\]
Hence, conditional on $\tau$, the signs $s_x$ form an Ising model with
couplings $d_e$. Applying the Edwards--Sokal coupling \cite{ES,Gr}
to this Ising model, we obtain the following Wolff cluster representation.

\begin{definition}[Wolff cluster representation]
Fix $B\subseteq V$ and $\eta:B\to S^2$.
The Heisenberg measure with boundary condition $\eta$ is
\[
 \mu_{G,b}^\eta(\dd\sigma)
 =\frac{\exp\big(\sum_{xy\in E}b_{xy}\sigma_x\cdot\sigma_y\big)}
        {Z_{G,b}^\eta}
   \prod_{x\in B}\delta_{\eta_x}(\dd\sigma_x)
   \prod_{x\notin B}\omega_3(\dd\sigma_x),
\]
where $Z_{G,b}^\eta$ is the normalizing constant. Given $\sigma$, open
each edge $e=xy$ independently with probability
$q_e(\sigma)=p_e\1_{\{s_x=s_y\}}$, where $p_e=1-e^{-2d_e}$.
The \emph{Wolff measure} \cite{Wolff,CC} is the joint law of $\sigma$
and the open edge set $F$ on $(S^2)^V\times\{0,1\}^E$,
\begin{equation}\label{wolff-law}
 \Prob_{G,b}^\eta(\dd\sigma,F)
 =\mu_{G,b}^\eta(\dd\sigma)
   \prod_{e\in F}q_e(\sigma)\prod_{e\notin F}\big(1-q_e(\sigma)\big).
\end{equation}
The components of $(V,F)$ are the \emph{Wolff clusters}. Write
$\phi_{G,b}^\eta(F)=\int\Prob_{G,b}^\eta(\dd\sigma,F)$ for the edge
marginal. We use superscripts $\mathrm f$ for $B=\varnothing$ and
$B,+$ for $\eta\equiv\ex$ on $B$.
\end{definition}

By the Edwards--Sokal coupling, under free boundary conditions the cluster
signs are independent and uniform on $\{\pm1\}$ given $\tau$ and $F$. Thus
$\E_{G,b}^{\mathrm f}[s_xs_y\mid\tau,F]=\1_{\{x\leftrightarrow y\}}$.
By rotation invariance, as in \cite[Corollary~4, Eq.~(7)]{CC},
\begin{equation}\label{cluster}
 0\le\ang{\sigma_x\cdot\sigma_y}^{(3)}_{G,b}
 =\sum_{i=1}^3\ang{\sigma_x^{(i)}\sigma_y^{(i)}}^{(3)}_{G,b}
 =3\E_{G,b}^{\mathrm f}\!\left[r_xr_y\1_{\{x\leftrightarrow y\}}\right]
 \le 3\phi_{G,b}^{\mathrm f}(x\leftrightarrow y).
\end{equation}

To apply the Peierls argument of Chayes \cite[Theorem~3 and its corollary]{ChayesXY}
to \eqref{cluster}, we need two ingredients. Lemma~\ref{cbc} lets us
decouple crossings of disjoint annuli by imposing $+$ boundary
conditions. Proposition~\ref{annulus} controls the crossing probability
of a single annulus.

\begin{lemma}[Comparison between boundary conditions, CBC]\label{cbc}
If $B\subseteq T\subseteq V$, then for every increasing event
$C\subseteq\{0,1\}^E$,
\[
                 \phi_{G,b}^{B,+}(C)\le\phi_{G,b}^{T,+}(C).
\]
\end{lemma}

Let $Q_n=\Z^2\cap[0,n]^2$ with its nearest-neighbour edges.
The eight translates $nz+Q_n$ with $z\in\Z^2$ and $\|z\|_\infty=1$
form a square annulus $A_n$ with inner boundary $B_{\rm in}=\partial Q_n$
and outer boundary $B_{\rm out}=\partial(\Z^2\cap[-n,2n]^2)$.
Let $C_n$ be the event that an open path in $A_n$ joins these boundaries.
The signs in $++$ and $-+$ specify the boundary conditions $\pm\ex$ on
$B_{\rm in}$ and $B_{\rm out}$, in that order.

At any fixed scale $n$, a path joining distant vertices must cross many
disjoint translates of $A_n$. In view of Lemma~\ref{cbc}, it therefore
suffices to make $\phi_{A_n,b}^{++}(C_n)$ small at a single scale,
uniformly in the couplings. The next proposition, proved in
Section~\ref{sec:annulus-proof}, is the main estimate of the paper.

\begin{prop}[Annulus crossing estimate]\label{annulus}
For every $0<\beta<\infty$,
\begin{equation}\label{ann-est}
 \inf_{n\ge1}\ \sup_{b\in[0,\beta]^{E(A_n)}}
                 \phi_{A_n,b}^{++}(C_n)=0 .
\end{equation}
\end{prop}

\begin{proof}[Proof of Theorem~\ref{main}]
We first prove the result for $N=3$. Fix $\varepsilon>0$ sufficiently small.
By Proposition~\ref{annulus}, we can choose $n$ such that
$\phi_{A_n,b}^{++}(C_n)\le\varepsilon$ uniformly in $b$.
By Lemma~\ref{cbc}, any $k$ fixed disjoint translates of $A_n$ are
all crossed with probability at most $\varepsilon^k$, since imposing
$++$ boundary conditions makes their crossings independent. A standard
Peierls argument on $n$-boxes gives \eqref{decay} via \eqref{cluster}.

Finally let $N>3$. Following \cite[Proposition~2.4]{AGS} (see also
\cite[Lemma~4.8]{OAI}), write
$\sigma_x=(\rho_x u_x,v_x)$ with $u_x\in S^2$, $v_x\in\R^{N-3}$ and
$\rho_x=\sqrt{1-|v_x|^2}$. Given $v$, the directions $(u_x)_{x\in V}$
have the law of the Heisenberg model with couplings
$b'_{xy}=b_{xy}\rho_x\rho_y\le\beta$. Write $\E_v$ for expectation over $v$.
By rotation invariance, we have $\E_v[\rho_x^2]=3/N$
for every $x$. Theorem~\ref{main} for $N=3$ and Cauchy--Schwarz give
\[
 0\le \frac3N\ang{\sigma_x\cdot\sigma_y}^{(N)}_{G,b}
 =\E_v\!\left[\rho_x\rho_y\ang{u_x\cdot u_y}^{(3)}_{G,b'}\right]
 \le \frac3N C_\beta e^{-c_\beta\|x-y\|_\infty}. \qedhere
\]
\end{proof}

\section{Proof of Proposition~\ref{annulus}}\label{sec:annulus-proof}

We work with $N=3$. We first use integer currents to bound the annulus
crossing probability by the stiffness, i.e., the second derivative of
the free energy with respect to the twist at zero. We then deduce
\eqref{ann-est} from Proposition~\ref{compare} and Lemma~\ref{lem:linear-twist}.

\subsection{From annulus crossings to stiffness}\label{current}

\begin{definition}[Boundary twist and stiffness]
Fix $B\subseteq V$ and $f:V\to\R$. For $t\in\R$, define the
\emph{boundary twist} $\eta(t)$ by
$\eta_x(t)=\cos(tf_x)\,\ex+\sin(tf_x)\,\ey$ for $x\in B$. Let
\begin{equation}\label{PK}
 P_B(t;f)=\frac{Z_{G,b}^{\eta(t)}}{Z_{G,b}^{B,+}},\qquad
 K_B(f)=-\left.\frac{\dd^2}{\dd t^2}\log P_B(t;f)\right|_{t=0}
       =-P_B''(0;f).
\end{equation}
We call $-\log P_B(t;f)$ the \emph{cost} of the twist and $K_B(f)$ its
\emph{stiffness}. Reflecting the second coordinate of every spin sends
$\eta(t)$ to $\eta(-t)$, so $P_B(\cdot;f)$ is even. Together with
$P_B(0;f)=1$, this gives the last equality in \eqref{PK}.
\end{definition}

\begin{lemma}\label{reversal}
On $A_n$ take $B=B_{\rm in}\cup B_{\rm out}$ and $f$ equal to $1$ on
$B_{\rm in}$ and $0$ on $B_{\rm out}$. Then $\eta(0)$ and $\eta(\pi)$
are the boundary conditions $++$ and $-+$, respectively, and
\[
 \phi_{A_n,b}^{++}(C_n)
 =1-\frac{Z_{A_n,b}^{-+}}{Z_{A_n,b}^{++}}
 =1-P_B(\pi;f).
\]
\end{lemma}
\begin{proof}
On $C_n^c$, we can flip the signs of all clusters touching $B_{\rm in}$
without changing the spins on $B_{\rm out}$. By the Edwards--Sokal coupling,
this gives a weight-preserving bijection from noncrossing $++$ configurations
to all $-+$ configurations.
\end{proof}

We next bound the crossing probability by twice the variance of the
net current into $B_{\rm in}$.

\begin{definition}[Integer current]
Fix nonnegative XY couplings $a=(a_e)_{e\in E}$ and give each edge an
arbitrary orientation. For $e=(x,y)$ directed from $x$ to $y$, put
$\nabla_e f=f_y-f_x$. Independently for each edge $e$, draw $N_e^+$ and
$N_e^-$ i.i.d.\ from $\mathrm{Poisson}(a_e/2)$ \cite[Section~2]{vEL}.
Let $J_e=N_e^+-N_e^-$ be the \emph{current} on $e$. For $x\in V$, we write
$(\partial J)_x=\sum_{e=(y,x)}J_e-\sum_{e=(x,y)}J_e$ for the net inflow at $x$.
Let $\Prob_B^a$ denote the law of $J$ conditioned on $\partial J=0$ on
$V\setminus B$. Under $\Prob_B^a$, we define the \emph{flux} $J(f)$ by
\begin{equation}\label{flux}
 J(f):=\sum_e J_e\nabla_e f=\sum_{x\in B}f_x(\partial J)_x .
\end{equation}
\end{definition}

\begin{lemma}[Current representation]\label{lem:current-representation}
We first sample $\sigma$ from $\mu_{G,b}^{B,+}$. Given $\sigma$, we sample
$J$ from $\Prob_B^a$ with $a_{xy}=b_{xy}R_xR_y$, where
$R_x=\sqrt{1-(\sigma_x^{(3)})^2}$. Let $\bP_B$ denote the law of $J$. Then
\begin{equation}\label{average}
 P_B(t;f)=\bE_B e^{\iu tJ(f)},\qquad K_B(f)=\bE_B[J(f)^2].
\end{equation}
In particular, for the annulus in Lemma~\ref{reversal},
\begin{equation}\label{cross}
 \phi_{A_n,b}^{++}(C_n)=2\bP_B(J(f)\text{ is odd})\le 2K_B(f).
\end{equation}
\end{lemma}
\begin{proof}
We first consider the XY model. Since $J_e$ is the difference of two
independent $\mathrm{Poisson}(a_e/2)$ random variables, we have
$\E e^{\iu uJ_e}=e^{a_e(\cos u-1)}$. Taking $u=\nabla_e\theta$ and
multiplying over all edges, we obtain
\[
 \exp\Big(\sum_e a_e\cos(\nabla_e\theta)\Big)
 =e^{\sum_e a_e}\E\exp\Big(\iu\sum_{x\in V}\theta_x(\partial J)_x\Big).
\]
We now integrate out the angles at all the vertices outside $B$.
This is where the condition $\partial J=0$ on $V\setminus B$ comes from.
Indeed, for each $x\notin B$, we have
$\int_0^{2\pi}e^{\iu\theta_x(\partial J)_x}\frac{\dd\theta_x}{2\pi}
=\1_{\{(\partial J)_x=0\}}$. Taking $\theta_x=tf_x$ on $B$ we obtain
\begin{equation}\label{char}
 p_B^a(t):=\E_B^a e^{\iu tJ(f)}
       =Z^a_{\XY,B}(tf|_B)/Z^a_{\XY,B}(0).
\end{equation}

For the Heisenberg model, 
let $r_x=|\sigma_x^{(3)}|$ and $R_x=\sqrt{1-r_x^2}$. We write $\sigma_x=(R_x\cos\theta_x,R_x\sin\theta_x,s_xr_x)$.
Conditional on $r$, $s_x$ and $(\cos\theta_x,\sin \theta_x)$ form independent Ising and
XY models with couplings $d_{xy}=b_{xy}r_xr_y$ and $a_{xy}=b_{xy}R_xR_y$
\cite[Eq.~(47)]{BS}. Hence,
\[
 Z_{G,b}^{\eta(t)}=\int_{[0,1]^{V\setminus B}}
 Z_{\Is}(d(r))\,Z_{\XY,B}^{a(r)}(tf|_B)\prod_{x\notin B}\dd r_x .
\]
Dividing by $Z_{G,b}^{B,+}$ gives the first
identity in \eqref{average}. The second follows by differentiating twice at zero.
For $f$ as in Lemma~\ref{reversal}, we have $J(f)\in\Z$ by \eqref{flux}. Taking
$t=\pi$ in \eqref{average} and using Lemma~\ref{reversal}, we obtain \eqref{cross}.
\end{proof}

\subsection{Subdivision into squares}\label{scale}

In this subsection, we prove that subdivision can only increase the
stiffness. We need the following comparison of boundary conditions,
proved in Section~\ref{proj}.

\begin{prop}\label{compare}
On any finite graph, let $B\subseteq T\subseteq V$ and
$D_b(f)=\sum_e b_e(\nabla_e f)^2$. Then $0\le K_B(f)\le K_T(f)$ and
\begin{equation}\label{wronskian}
 0\le P_B(t;f)-P_T(t;f)\le |t|e^{t^2D_b(f)}\sqrt{K_T(f)-K_B(f)}
 \qquad(t\in\R).
\end{equation}
\end{prop}

We now take $G=Q_n$ and $B=\partial Q_n$ and write $P_{n,b,f}(t)$ and
$K_{n,b}(f)$ for $P_B(t;f)$ and $K_B(f)$, respectively. For fixed $\beta>0$, let
\[
 \mathcal A_n=\{(b,f):0\le b_e\le\beta,\ f(0)=0,\ |\nabla_e f|\le1/n\},\quad
 M_n=\max_{\mathcal A_n} K_{n,b}(f),\quad M_*=\inf_n M_n .
\]
By rotation invariance, we may assume $f(0)=0$ without changing $K_{n,b}(f)$.
With this choice, $\mathcal A_n$ is compact and the maximum is attained.

\begin{lemma}\label{lem:subdivision}
For $0\le b_e\le\beta$ we have $\phi^{++}_{A_n,b}(C_n)\le16M_n$.
Moreover, for any $(b,f)\in\mathcal A_{mn}$ attaining $M_{mn}$, we have
\begin{equation}\label{sandwich}
 M_*\le M_{mn}=K_{\partial Q_{mn}}(f)\le K_T(f)\le M_n,
\end{equation}
where $T$ is the union of the boundaries of the $m^2$ squares of side length $n$.
\end{lemma}
\begin{proof}
On $A_n$, let $B=B_{\rm in}\cup B_{\rm out}$ and $f(x)=1-\dist_\infty(x,Q_n)/n$.
Let $T$ be the union of the boundaries of the eight translates of $Q_n$.
In both subdivisions we count each shared edge only once. By \eqref{cross} and Proposition~\ref{compare},
\[
 \phi^{++}_{A_n,b}(C_n)\le 2K_B(f)
 \le 2K_T(f)\le 16M_n,
\]
where the last inequality follows from additivity and
$|\nabla_e f|\le 1/n$.

Now we prove \eqref{sandwich}. On the $j$th square of $Q_{mn}$, with lower left corner $x_j$ and
coupling constants $b_j$, let $f_j(u)=m(f(x_j+u)-f(x_j))$. Then
$|\nabla_e f_j|\le m/(mn)=1/n$, so $(b_j,f_j)\in\mathcal A_n$ and
\begin{equation}\label{product}
 P_T(t;f)=\prod_{j=1}^{m^2}P_{n,b_j,f_j}(t/m),\qquad
 K_T(f)=\frac1{m^2}\sum_{j=1}^{m^2}K_{n,b_j}(f_j)\le M_n .
\end{equation}
In two dimensions the factor $m^{-2}$ from differentiating twice
cancels the number of squares. This proves \eqref{sandwich}.
\end{proof}

By Lemma~\ref{lem:subdivision}, it remains to show that $M_*=0$.
We will combine the comparison estimate \eqref{wronskian} and the product
formula \eqref{product} with a linear upper bound on the cost of a boundary twist.

\subsection{The cost of a boundary twist}\label{sec:twist-cost}

To establish a linear upper bound, we need to find rotations that send $\ex$ and $\eta_x(A)$ to a common
direction at low cost. Since $N=3$, we can take $\ez$, which is orthogonal
to both $\ex$ and $\eta_x(A)$.

\begin{lemma}[Linear upper bound]\label{lem:linear-twist}
For $(b,f)\in\mathcal A_L$ and $1\le A\le L$, there exists a universal constant $C$ such that
$-\log P_{L,b,f}(A)\le C\beta A$.
\end{lemma}
\begin{proof}
By rotation invariance, we can replace the $+$ boundary condition in the
denominator of \eqref{PK} by $\sigma_x=\ez$ on $\partial Q_L$.
Let $\ang{\cdot}_0$ denote the expectation under this law. For \(x\in Q_L\), let \(v_x=\cos(Af_x)\mathbf e_1+\sin(Af_x)\mathbf e_2\).
For arbitrary rotations $S_x$ such that $S_x\ez=v_x$ on $\partial Q_L$,
we change variables $\sigma_x\mapsto S_x\sigma_x$ in the numerator and get that
$P_{L,b,f}(A)=\ang{\exp(-\sum_{xy}b_{xy}\sigma_x^\top(I-S_x^\top S_y)\sigma_y)}_0$.
Using Jensen's inequality, we obtain
\begin{equation}\label{eq:rotation-cost}
 -\log P_{L,b,f}(A)\le
 \sum_{xy}b_{xy}\ang{\sigma_x^\top(I-S_x^\top S_y)\sigma_y}_0
 \le \tfrac12\sum_{xy}b_{xy}\|S_x-S_y\|_{\op}^2 .
\end{equation}
Since the law is invariant under reflection in each of the first two
coordinates, we obtain $\ang{\sigma_x^{(i)}\sigma_y^{(j)}}_0=0$ for $i\ne j$.
Hence, we can replace $I-S_x^\top S_y$ by its symmetric part
$\tfrac12(S_x-S_y)^\top(S_x-S_y)$.

On the boundary, we want to send $\ez$ to $v_x$. The vector $\ez+v_x$
points halfway between them. So we take $u_x$ in this direction and
rotate by $180^\circ$ about $u_x$, as shown in Figure~\ref{fig:half-turn}.

\begin{figure}[htbp]
\centering
\begin{tikzpicture}[scale=2.25,>=stealth]
  \def\az{24}
  \def\el{15}
  \coordinate (O) at (0,0);
  \coordinate (N) at (0,{cos(\el)});
  \coordinate (V) at ({cos(\az)},{-sin(\az)*sin(\el)});
  \coordinate (U) at ({cos(\az)/sqrt(2)},
                      {(cos(\el)-sin(\az)*sin(\el))/sqrt(2)});
  \shade[ball color=link!35,opacity=.14] (O) circle (1);
  \draw[black!55,thin] (O) circle (1);
  \draw[black!45,thin,dashed] (1,0) arc (0:180:1 and {sin(\el)});
  \draw[black!55,thin] (-1,0) arc (180:360:1 and {sin(\el)});
  \draw[black!50,densely dotted] (N) -- (V) coordinate[midway] (M);
  \draw[->,thick] (O) -- (N);
  \draw[->,thick] (O) -- (V);
  \draw[->,link,line width=1pt] (O) -- (U);
  \fill[link] (M) circle (.5pt);
  \node[above] at (0,1) {$\ez$};
  \node[right,inner sep=2pt] at (1,{ -sin(\az)*sin(\el) }) {$v_x$};
  \node[link,above right,inner sep=1pt] at (.735,.74) {$u_x$};
  \fill (O) circle (.55pt);
  \def\orbit#1{plot[variable=\t,domain=#1,samples=56] ({(1-cos(\t))*cos(\az)/2-sin(\t)*sin(\az)/sqrt(2)},
              {(1+cos(\t))*cos(\el)/2-(1-cos(\t))*sin(\az)*sin(\el)/2
                   -sin(\t)*cos(\az)*sin(\el)/sqrt(2)})}
  \draw[orange!48!black,opacity=.62,dashed,thin] \orbit{180:360};
  \draw[white,opacity=.8,line width=2.7pt] \orbit{4:176};
  \draw[orange!68!black,line width=1.3pt,->]
    \orbit{0:81};
  \draw[orange!68!black,line width=1.3pt]
    \orbit{81:180};
  \node[orange!68!black] at (-.26,.59) {$180^\circ$};
\end{tikzpicture}
\caption{At a boundary vertex $x$, a half-turn about $u_x=(\ez+v_x)/\sqrt{2}$ sends $\ez$ to $v_x$.}
\label{fig:half-turn}
\end{figure}
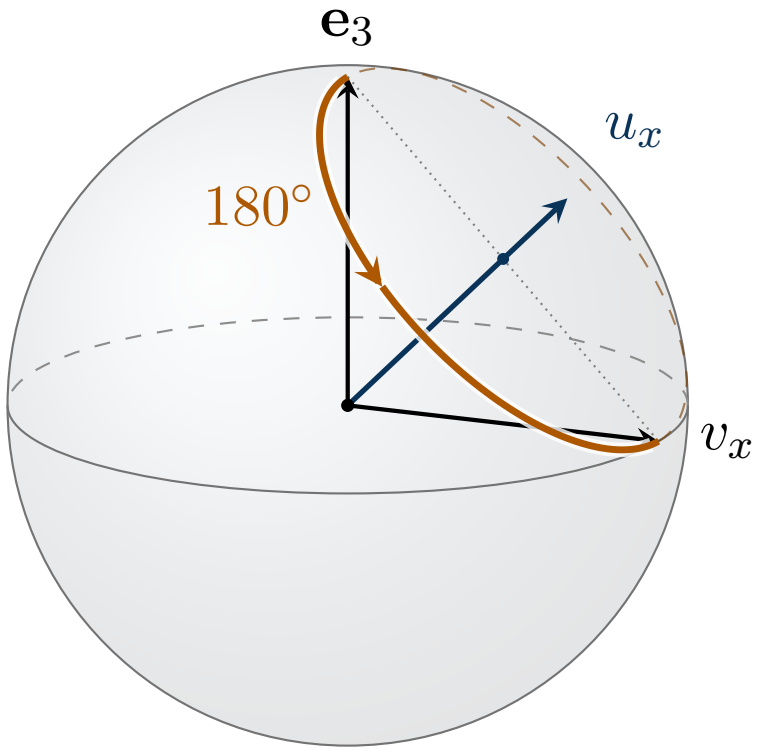

We now extend the rotations to $Q_L$. By \eqref{eq:rotation-cost}, an edge
$xy$ does not contribute to the upper bound if $S_x=S_y$. Hence we would
like to take the same rotation away from the boundary. For this purpose,
we take the axis in the direction $\ez+h_xv_x$. Since $v_x$
changes by at most $A/L$ per edge, we let $h_x$ decrease from $1$ to $0$
across a strip of width $w=L/A$. More precisely, we set
\[
 h_x=(1-\dist(x,\partial Q_L)/w)_+,\quad
 u_x=\frac{\ez+h_xv_x}{\sqrt{1+h_x^2}},\qquad S_x=2u_xu_x^\top-I .
\]
On $\partial Q_L$ we have $h_x=1$ and hence $S_x\ez=v_x$. At distance
at least $w$ from $\partial Q_L$, we have $u_x=\ez$. For adjacent $x,y$,
both $|h_x-h_y|$ and $|v_x-v_y|$ are bounded by $1/w$, so
$\|S_x-S_y\|_{\op}\le C/w$. Since only $O(Lw)$ edges contribute to
\eqref{eq:rotation-cost}, we obtain the desired bound $C\beta L/w=C\beta A$.
\end{proof}

\begin{proof}[Conclusion of the proof of Proposition~\ref{annulus}]
By Lemma~\ref{lem:subdivision}, it suffices to show that $M_*=0$.
Fix $A\ge1$ and $n\ge1$. Let $(b,f)\in\mathcal A_{mn}$ attain $M_{mn}$.
Taking logarithms on both sides of the first identity in \eqref{product}
and expanding at zero, we have, as $m\to\infty$,
\[
 \log P_T(A;f)=\sum_{j=1}^{m^2}\log P_{n,b_j,f_j}(A/m)
              =-\tfrac12 A^2 K_T(f)+o(1).
\]
For fixed $n$, the error in each summand is
$o(m^{-2})$ uniformly in $(b_j,f_j)\in\mathcal A_n$, since
$(\log P_{n,b,f})''$ is continuous on $\mathcal A_n\times[-1,1]$.
Recall from \eqref{sandwich} that $M_*\le M_{mn}\le K_T(f)\le M_n$.
Combining the above estimate with \eqref{wronskian} and
Lemma~\ref{lem:linear-twist}, we obtain, for $mn\ge A$,
\[
 e^{-C\beta A}\le P_{mn,b,f}(A)
 \le e^{-M_*A^2/2+o(1)}+A e^{4\beta A^2}\sqrt{M_n-M_*},
\]
where we used $D_b(f)\le 2mn(mn+1)\beta/(mn)^2\le4\beta$.
Letting $m\to\infty$ and then taking the infimum over $n$, we obtain
$e^{-C\beta A}\le e^{-M_*A^2/2}$. Hence $M_*\le 2C\beta/A$ for all
$A\ge1$. Letting $A\to\infty$ gives $M_*=0$, as desired.
\end{proof}

\section{Proofs of the comparison inequalities}\label{proj}

\subsection{Comparison of the currents}
In this subsection, we prove Proposition~\ref{compare}. Recall from
\eqref{average} that the stiffness is the second moment of $J(f)$.
For two independent currents $J_1,J_2$, we can write the difference of
the two second moments as $\E[(J_1+J_2)(f)(J_1-J_2)(f)]$.
Hence it is natural to consider the joint law of $J_1+J_2$ and $J_1-J_2$.
For this purpose, we adapt Tokushige's argument~\cite[Eq.~(3.1)]{Tok}.

\begin{lemma}[Sum and difference of two currents]\label{replica}
Let $B\subseteq T$ and $a^+\ge a^-\ge0$ edgewise. For independent currents
$J_1\sim\Prob_T^{a^+}$ and $J_2\sim\Prob_B^{a^-}$ there is a $\sigma$-field
$\cF$ on an extension such that $J_1+J_2$ and $J_1-J_2$ are conditionally
i.i.d.\ given $\cF$.
\end{lemma}
\begin{proof}
Before conditioning, split $J_1=J_0+L$ into independent Poisson currents
of parameters $a^-$ and $a^+-a^-$. Let $S=J_0+J_2$, $D=J_0-J_2$.
For $a=a_e^-$ and $N_e\sim\mathrm{Poisson}(2a)$,
\[
 \E e^{\iu(sS_e+tD_e)}
 =e^{a(\cos(s+t)+\cos(s-t)-2)}
 =e^{2a(\cos s\cos t-1)}
 =\E[(\cos s)^{N_e}(\cos t)^{N_e}].
\]
Hence, independently on each edge, we may sample $N_e$ and then $S_e,D_e$
as independent sums of $N_e$ fair signs. Given $L,(N_e)_e$, the currents
$L+S$ and $L+D$ are therefore i.i.d.

It remains to impose the conditions on the two currents. For $x\notin T$,
both $J_1+J_2$ and $J_1-J_2$ must have zero inflow at $x$. For
$x\in T\setminus B$, we only require $(\partial J_2)_x=0$, i.e.,
$(\partial(J_1+J_2))_x=(\partial(J_1-J_2))_x$. Let $q$ be their common
inflow on $T\setminus B$. Once we fix $q$, we impose the same condition
separately on $L+S$ and $L+D$. Hence the two currents are conditionally
i.i.d.\ given $\cF=\sigma(L,(N_e)_e,q)$.
\end{proof}

\begin{proof}[Proof of Proposition~\ref{compare}]
We first fix $a^-\le a^+\le b$. Let $J_1,J_2$ be as in Lemma~\ref{replica}
and write $X=J_1(f)$, $Y=J_2(f)$, $U=X+Y$ and $W=X-Y$.
Let $p_X$ and $p_Y$ denote the characteristic functions of $X$ and $Y$,
respectively. By symmetry, $p_X(t)=\E\cos(tX)$ and $p_Y(t)=\E\cos(tY)$.
Since $U$ and $W$ are conditionally i.i.d.\ given $\cF$, we have
\begin{align}
 \delta:=\E X^2-\E Y^2
 &=\E[UW]=\E\!\left[\E[U\mid\cF]^2\right],\label{delta}\\
 p_Y(t)-p_X(t)
 &=2\E[\sin(tU/2)\sin(tW/2)]
 =2\E\!\left[\E[\sin(tU/2)\mid\cF]^2\right].\label{sine}
\end{align}
We now estimate the derivative of $p_Y/p_X$. For the denominator,
applying \eqref{sine} to $T\subseteq V$ with both sets of coupling
constants equal to $a^+$, we obtain
\[
 p_X(t)\ge p_V^{a^+}(t)=
 \exp\Big(\sum_e a_e^+(\cos(t\nabla_e f)-1)\Big)
 \ge e^{-t^2D_b(f)/2}.
\]
For the numerator, by independence of $X,Y$ and symmetry of $Y$, we have
$p_X'(t)p_Y(t)-p_X(t)p_Y'(t)=\iu\E[Ue^{\iu tW}]$.
Conditioning on $\cF$ and applying Cauchy--Schwarz together with \eqref{delta}, we obtain
\[
 |p_X'(t)p_Y(t)-p_X(t)p_Y'(t)|
 =|\E[Ue^{\iu tW}]|
 =\big|\E\big[\E[U\mid\cF]\E[e^{\iu tW}\mid\cF]\big]\big|\le\sqrt\delta .
\]
Combining the above two estimates, we have
$|(p_Y/p_X)'(t)|\le e^{t^2D_b(f)}\sqrt\delta$.
Integrating from $0$ to $t$ and using $p_X(t)\le1$ and \eqref{sine}, we obtain
\[
 0\le p_Y(t)-p_X(t)\le |t|e^{t^2D_b(f)}\sqrt\delta .
\]

Now we consider the Heisenberg model. By Lemma~\ref{radial} below with
$v=\ez$, we can couple $r^B$ and $r^T$ such that $a(r^B)\le a(r^T)$.
Given $r^B,r^T$, we apply the above estimate with $a^-=a(r^B)$ and
$a^+=a(r^T)$. By \eqref{average}, we have
$\E\delta=K_T(f)-K_B(f)\ge0$. Taking expectations and using
$\E\sqrt\delta\le\sqrt{\E\delta}$, we obtain \eqref{wronskian}.
\end{proof}

\subsection{Absolute projections and open edges}
In the proof of Proposition~\ref{compare}, we used a coupling of the
absolute values of the third coordinates of the spins. To prove
Lemma~\ref{cbc}, we need a similar coupling for the first coordinates.

\begin{lemma}[Absolute projections]\label{radial}
For $v=\ex$ or $\ez$, let $r^B$ have the law of
$(|\sigma_x\cdot v|)_{x\in V}$ under $\mu_{G,b}^{B,+}$.
For $B\subseteq T$ and each choice of $v$, we can couple $r^B$ and $r^T$ so that
\[
 v=\ex:\quad r^B\le r^T,\quad d(r^B)\le d(r^T),\qquad
 v=\ez:\quad r^B\ge r^T,\quad a(r^B)\le a(r^T).
\]
\end{lemma}
\begin{proof}
For $v=\ex$, the result follows from Campbell and Chayes~\cite[Corollary~2]{CC}
by taking the external fields $H\1_B\ex$ and $H\1_T\ex$ and letting $H\to\infty$.

We now consider the case $v=\ez$, following the proof of~\cite[Lemma~2]{CC}.
For $H>0$ and $s\in[0,1]$, we take the external field $\lambda_x\ex$ at $x$,
where $\lambda_x=H(\1_B(x)+(1-s)\1_{T\setminus B}(x))$. Note that $s=0$
and $s=1$ correspond to the fields on $T$ and $B$, respectively.
As in Section~\ref{current}, the density of $r$ is proportional to
\[
 w(r,s)=Z_{\Is}(d)\,Z_{\XY}\big(a,(\lambda_xR_x)_x\big),\qquad
 R_x=\sqrt{1-r_x^2}.
\]
We claim that $r$ is stochastically increasing in $s$. To see this,
we add one spin of angle zero and couple it to each XY spin at $x$ with
coupling constant $\lambda_xR_x$. By rotation invariance, we can integrate
over the angle of this additional spin without changing the partition
function. Hence, by the Griffiths--Ginibre inequalities~\cite{Gin}, for
either factor $Z$ the first and second derivatives of $\log Z$ with
respect to the coupling constants are nonnegative.

Recall that $d_{xy}=b_{xy}r_xr_y$ and $a_{xy}=b_{xy}R_xR_y$. As functions
of $(r,s)$, the Ising couplings are nondecreasing, whereas the XY couplings
$a_{xy}$ and $\lambda_xR_x$ are nonincreasing. Moreover, all these
couplings have nonnegative mixed derivatives in distinct variables.
By the chain rule, we have $\partial_{ij}\log w\ge0$ for $i\ne j$ in
the interior. By continuity, $w$ satisfies the FKG lattice condition
on the closed cube~\cite{FKG}. This proves the claim by~\cite[Theorem~4.2]{GG}.

We can thus couple the laws at $s=0$ and $s=1$ in increasing order.
Taking a subsequential limit as $H\to\infty$, we obtain $r^T\le r^B$.
\end{proof}

\begin{proof}[Proof of Lemma~\ref{cbc}]
We follow \cite[Corollaries~2--3]{CC} (see also \cite[Lemma~2]{ChayesXY}).
Take $v=\ex$. Given $r$, the Edwards--Sokal coupling yields the FK law
with $q=2$ and $B$ wired, since each cluster disjoint from $B$ has two
sign choices.
Given the other edges, $e$ opens with probability $p_e$ if its endpoints
are connected after wiring, and $p_e/(2-p_e)$ otherwise. This increases
with the open edges, $p_e$ and the wired set. Couple the amplitudes by
Lemma~\ref{radial}, apply Holley's inequality \cite[Theorem~4.4]{Gr}
conditionally and average. Zero couplings follow by continuity.
\end{proof}

\enlargethispage{\baselineskip}\medskip\noindent\textbf{Acknowledgments.}\quad
The author thanks Xin Sun for his useful comments and suggestions.
The author was supported by Beijing Natural Science Foundation (Grant No.~QY26005).

\begingroup
\footnotesize
\hypersetup{hidelinks}
\let\origthebibliography\thebibliography
\renewcommand{\thebibliography}[1]{%
  \origthebibliography{NLSM26}%
  \setlength{\itemsep}{2.25pt}%
  \setlength{\parsep}{0pt}}
\bibliographystyle{alpha-links}
\bibliography{references}

@article{AGS,
  author        = {Aru, Juhan and Garban, Christophe and Sep\'{u}lveda, Avelio},
  title         = {Percolation for 2{D} classical {H}eisenberg model and exit sets of vector valued {GFF}},
  journal       = {Comm. Math. Phys.},
  fjournal      = {Communications in Mathematical Physics},
  year          = {2025},
  volume        = {406},
  number        = {2},
  pages         = {Paper No. 37, 40},
  eid           = {37},
  doi           = {10.1007/s00220-024-05208-y},
  url           = {https://doi.org/10.1007/s00220-024-05208-y},
  issn          = {0010-3616,1432-0916},
  mrnumber      = {4852148},
  mrclass       = {60K35 (60G60 82B43)},
  mrreviewer    = {Jacob\ Richey}
}

@article{BS,
  author        = {{Bruckmann}, Falk and {Sulejmanpasic}, Tin},
  title         = {{Nonlinear sigma models at nonzero chemical potential: Breaking up instantons and the phase diagram}},
  journal       = {Phys. Rev. D},
  year          = {2014},
  month         = nov,
  volume        = {90},
  number        = {10},
  pages         = {105010},
  eid           = {105010},
  archivePrefix = {arXiv},
  eprint        = {1408.2229},
  primaryClass  = {hep-th},
  doi           = {10.1103/PhysRevD.90.105010},
  adsurl        = {https://scixplorer.org/abs/2014PhRvD..90j5010B}
}

@article{CC,
  author        = {Campbell, M. and Chayes, L.},
  title         = {The isotropic {$O(3)$} model and the {W}olff representation},
  journal       = {J. Phys. A},
  fjournal      = {Journal of Physics. A. Mathematical and General},
  year          = {1998},
  volume        = {31},
  number        = {13},
  pages         = {L255--L259},
  doi           = {10.1088/0305-4470/31/13/002},
  url           = {https://doi.org/10.1088/0305-4470/31/13/002},
  issn          = {0305-4470,1751-8121},
  mrnumber      = {1621490},
  mrclass       = {82B43 (82B26)}
}

@article{ChayesXY,
  author        = {Chayes, L.},
  title         = {Discontinuity of the spin-wave stiffness in the two-dimensional {XY} model},
  journal       = {Comm. Math. Phys.},
  fjournal      = {Communications in Mathematical Physics},
  year          = {1998},
  volume        = {197},
  number        = {3},
  pages         = {623--640},
  doi           = {10.1007/s002200050466},
  url           = {https://doi.org/10.1007/s002200050466},
  issn          = {0010-3616,1432-0916},
  mrnumber      = {1652795},
  mrclass       = {82B20 (82B43)},
  mrreviewer    = {Wei-Shih\ Yang}
}

@article{DHY,
  author        = {{Ding}, Jian and {Huang}, Fenglin and {Yang}, Peng},
  title         = {{Exponential decay for the two-dimensional Heisenberg model}},
  journal       = {arXiv e-prints},
  year          = {2026},
  month         = nov,
  pages         = {arXiv:2611.04908},
  eid           = {arXiv:2611.04908},
  version       = {2},
  archivePrefix = {arXiv},
  eprint        = {2611.04908},
  primaryClass  = {math.PR},
  doi           = {10.48550/arXiv.2611.04908},
  url           = {https://arxiv.org/abs/2611.04908v2},
  adsurl        = {https://scixplorer.org/abs/2026arXiv261104908D}
}

@article{ES,
  author        = {Edwards, Robert G. and Sokal, Alan D.},
  title         = {Generalization of the {F}ortuin--{K}asteleyn--{S}wendsen--{W}ang representation and {M}onte {C}arlo algorithm},
  journal       = {Phys. Rev. D},
  fjournal      = {Physical Review. D. Particles and Fields. Third Series},
  year          = {1988},
  volume        = {38},
  number        = {6},
  pages         = {2009--2012},
  doi           = {10.1103/PhysRevD.38.2009},
  url           = {https://doi.org/10.1103/PhysRevD.38.2009},
  issn          = {0556-2821},
  mrnumber      = {965465},
  mrclass       = {82-04 (81-08 81E25 82-08 82A68)}
}

@article{FKG,
  author        = {Fortuin, C. M. and Kasteleyn, P. W. and Ginibre, J.},
  title         = {Correlation inequalities on some partially ordered sets},
  journal       = {Comm. Math. Phys.},
  fjournal      = {Communications in Mathematical Physics},
  year          = {1971},
  volume        = {22},
  pages         = {89--103},
  doi           = {10.1007/BF01651330},
  url           = {http://projecteuclid.org/euclid.cmp/1103857443},
  issn          = {0010-3616,1432-0916},
  mrnumber      = {309498},
  mrclass       = {82.62},
  mrreviewer    = {C.\ A.\ Hurst}
}

@article{Gin,
  author        = {Ginibre, J.},
  title         = {General formulation of {G}riffiths' inequalities},
  journal       = {Comm. Math. Phys.},
  fjournal      = {Communications in Mathematical Physics},
  year          = {1970},
  volume        = {16},
  pages         = {310--328},
  doi           = {10.1007/BF01646537},
  url           = {http://projecteuclid.org/euclid.cmp/1103842172},
  issn          = {0010-3616,1432-0916},
  mrnumber      = {269252},
  mrclass       = {82.46},
  mrreviewer    = {M.\ Gl\"{u}ck}
}

@article{GG,
  author        = {Graham, B. T. and Grimmett, G. R.},
  title         = {Influence and sharp-threshold theorems for monotonic measures},
  journal       = {Ann. Probab.},
  fjournal      = {The Annals of Probability},
  year          = {2006},
  volume        = {34},
  number        = {5},
  pages         = {1726--1745},
  doi           = {10.1214/009117906000000278},
  url           = {https://doi.org/10.1214/009117906000000278},
  issn          = {0091-1798,2168-894X},
  mrnumber      = {2271479},
  mrclass       = {60E15 (60K35 82B43)},
  mrreviewer    = {Elchanan\ Mossel}
}

@book{Gr,
  author        = {Grimmett, Geoffrey},
  title         = {{Probability on Graphs: Random Processes on Graphs and Lattices}},
  series        = {Institute of Mathematical Statistics Textbooks},
  publisher     = {Cambridge University Press},
  address       = {Cambridge},
  year          = {2010},
  volume        = {1},
  pages         = {xii+247},
  doi           = {10.1017/CBO9780511762550},
  url           = {https://doi.org/10.1017/CBO9780511762550},
  isbn          = {978-0-521-14735-4},
  mrnumber      = {2723356},
  mrclass       = {60K35 (05C80 05C81 60G50 60J10 82B43)},
  mrreviewer    = {Russell\ Lyons}
}

@misc{NLSM,
  author        = {{NLSM community}},
  shortauthor   = {NLSM},
  title         = {{Exponential spin decay in the planar $O(n)$ model}},
  howpublished  = {Notes in R.~Bauerschmidt's {GitHub} repository},
  month         = dec,
  year          = {2026},
  url           = {https://github.com/bauerscr/nlsm/blob/49ab29b0f9b13549d7a17e7c4b433c9ea4c0ddc9/o3decay.tex}
}

@misc{OAI,
  author        = {{OpenAI}},
  shortauthor   = {OAI},
  title         = {{Exponential decay in two-dimensional classical $O(n)$ models}},
  year          = {2026},
  month         = {September},
  url           = {https://github.com/openai/math/tree/main/preprints/Exponential-decay-in-two-dimensional-classical-On-models-September-23-2026},
  howpublished  = {Preprint}
}

@article{Polyakov,
  author        = {{Polyakov}, A.~M.},
  title         = {{Interaction of Goldstone particles in two dimensions. Applications to ferromagnets and massive Yang--Mills fields}},
  journal       = {Phys. Lett. B},
  year          = {1975},
  month         = oct,
  volume        = {59},
  number        = {1},
  pages         = {79--81},
  doi           = {10.1016/0370-2693(75)90161-6},
  adsurl        = {https://scixplorer.org/abs/1975PhLB...59...79P}
}

@article{Tok,
  author        = {Tokushige, Yuki},
  title         = {Graphical proof of {G}inibre's inequality},
  journal       = {J. Stat. Phys.},
  fjournal      = {Journal of Statistical Physics},
  year          = {2025},
  volume        = {192},
  number        = {2},
  pages         = {Paper No. 25, 7},
  eid           = {25},
  doi           = {10.1007/s10955-024-03378-6},
  url           = {https://doi.org/10.1007/s10955-024-03378-6},
  issn          = {0022-4715,1572-9613},
  mrnumber      = {4859179},
  mrclass       = {82B20}
}

@article{vEL,
  author        = {van Engelenburg, Diederik and Lis, Marcin},
  title         = {An elementary proof of phase transition in the planar {XY} model},
  journal       = {Comm. Math. Phys.},
  fjournal      = {Communications in Mathematical Physics},
  year          = {2023},
  volume        = {399},
  number        = {1},
  pages         = {85--104},
  doi           = {10.1007/s00220-022-04550-3},
  url           = {https://doi.org/10.1007/s00220-022-04550-3},
  issn          = {0010-3616,1432-0916},
  mrnumber      = {4567369},
  mrclass       = {82B26 (82B20)},
  mrreviewer    = {Malin\ P.\ Forsstr\"{o}m}
}

@article{Wolff,
  author        = {{Wolff}, Ulli},
  title         = {{Collective Monte Carlo updating for spin systems}},
  journal       = {Phys. Rev. Lett.},
  year          = {1989},
  month         = jan,
  volume        = {62},
  number        = {4},
  pages         = {361--364},
  doi           = {10.1103/PhysRevLett.62.361},
  adsurl        = {https://scixplorer.org/abs/1989PhRvL..62..361W}
}
\endgroup
\end{document}